\documentclass[11pt]{article}
\usepackage[T1]{fontenc}
\usepackage{lmodern}
\usepackage[margin=1.15in]{geometry}
\usepackage{amsmath,amssymb,amsthm,mathtools}
\usepackage{microtype}
\usepackage[hidelinks,pdftitle={Dangerous Acyclic Digraphs without Finitary Yablo Minors}]{hyperref}
\usepackage{enumitem}
\usepackage{comment}
\usepackage{tikz}
\usetikzlibrary{arrows.meta,positioning,calc,fit}
\tikzset{arc/.style={-{Stealth[length=2mm]},semithick}, vert/.style={circle,draw,inner sep=2pt,minimum size=5.5mm,font=\small}, fibre/.style={draw,rounded corners=2pt,inner sep=4pt}}

\definecolor{lize}{HTML}{B9B9EF}
\definecolor{ange}{HTML}{DF4857}
\definecolor{saku}{HTML}{EC93B7}
\definecolor{yui}{HTML}{BBB3E2}
\definecolor{sara}{HTML}{F0D353}
\definecolor{nijiorange}{HTML}{D97706}
\definecolor{nijipink}{HTML}{DE496E}
\definecolor{nijiblue}{HTML}{4386C6}
\definecolor{nijigreen}{HTML}{479D70}

\newtheorem{theorem}{Theorem}[section]
\newtheorem{lemma}[theorem]{Lemma}
\newtheorem{proposition}[theorem]{Proposition}
\newtheorem{corollary}[theorem]{Corollary}
\theoremstyle{definition}
\newtheorem{definition}[theorem]{Definition}
\newtheorem{example}[theorem]{Example}
\theoremstyle{remark}
\newtheorem{remark}[theorem]{Remark}
\newcommand{\N}{\mathbb N}
\newcommand{\Y}{\mathbb Y}

\newcommand{\out}{N^+}
\newcommand{\cat}{\mathbin{{}^\frown}}
\newcommand{\minor}{\preceq_f}
\newcommand{\notminor}{\npreceq_f}

\title{A Note on Dangerous Acyclic Digraphs without Finitary Yablo Minors}
\author{Qianli Zeng}
\date{December 2026}

\begin{document}

\maketitle

\begin{abstract}

It was conjectured that every dangerous acyclic digraph contains the Yablo digraph as a finitary minor. We construct a countable acyclic digraph on which there is a paradox (a Boolean network without a fixed point), but which contains no such minor. This refutes Conjectures A and D of Beringer (2025). A second counterexample to D is the countably infinite bidirected star, whose maximal acyclic spanning subdigraphs all have finite character. We also construct an acyclic digraph of cardinality continuum with neither a kernel nor a finitary Yablo minor, refuting Conjectures W and C. We also prove that every dangerous acyclic digraph with at most countably many ends contains a finitary Yablo minor, removing the normality assumption in Beringer's theorem. 

\end{abstract}


\section{Introduction}

Consider a system of sentences whose truth values are determined by the truth values of other sentences in the system. Such a system is paradoxical if no assignment of classical truth values satisfies all its truth conditions. The liar, for example, says of itself that it is false. Using $1$ for truth and $0$ for falsity, we obtain the equation $x=1-x$, which has no solution.

The reference pattern of a system of sentences can be represented by a directed graph (digraph). The vertices represent the sentences, and an arc from one vertex to another indicates that the former sentence refers to the latter. For the liar the graph is a single vertex with a loop. Yablo's paradox \cite{Yablo}, on the other hand, consists of sentences indexed by $\N=\{0,1,2,\ldots\}$, each saying that all the later sentences are false. Its equations are

\begin{equation}\label{eq:yablo}
x_i=1\quad\Longleftrightarrow\quad (\forall j>i)\ x_j=0.
\end{equation}

\begin{figure}[htbp]
\centering
\begin{tikzpicture}[x=1cm,y=1cm]
\node[vert] (l) at (0,0) {$x$}; \draw[arc] (l) edge[loop above,min distance=10mm] (l);
\node[below=7mm of l] {Liar};
\begin{scope}[xshift=2.2cm]
\foreach \i in {0,1,2,3}{\node[vert] (y\i) at (\i*1.05,0) {$\i$};}
\foreach \i/\j in {0/1,1/2,2/3}{\draw[arc] (y\i)--(y\j);}
\foreach \i/\j/\a in {0/2/30,1/3/30,0/3/47}{\draw[arc] (y\i) to[bend left=\a] (y\j);}
\node at (4.05,0) {$\cdots$}; \draw[arc,dashed] (y3)--(3.8,0);
\node at (1.7,-0.65) {Yablo digraph};
\end{scope}
\end{tikzpicture}

\caption{The liar graph and the Yablo digraph.}\label{fig:liaryablo}
\end{figure}
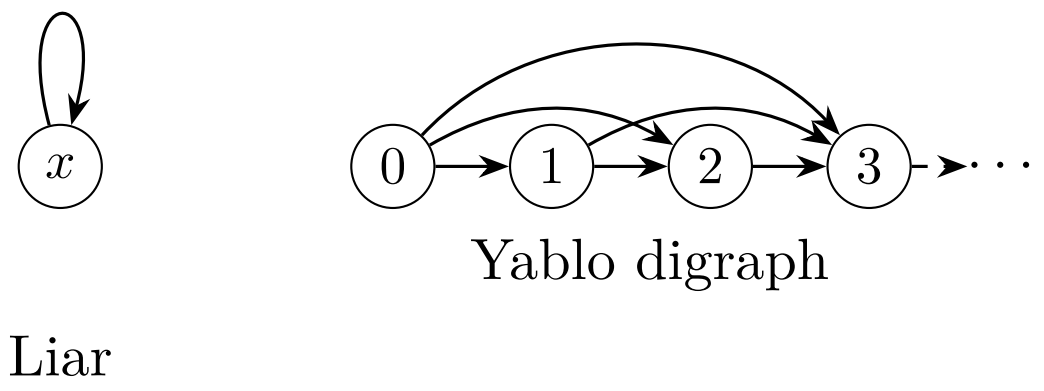

If $x_i=1$ for some $i$, all later values are zero, so the equation at $i+1$ implies $x_{i+1}=1$, a contradiction. If all values are zero, the equation at $0$ implies $x_0=1$. The reference graph is the Yablo digraph $\Y=(\N,\{(i,j):i<j\})$, which contains no directed cycle (Figure~\ref{fig:liaryablo}).

Rabern, Rabern and Macauley \cite{RRM} call a digraph dangerous if it is the reference graph of some paradox in their infinitary propositional language. They ask for a graph-theoretic characterization of dangerous digraphs. In particular, they show that a finite digraph is dangerous exactly when it contains a directed cycle. A directed cycle is a subdivision of the liar graph: replacing the liar's loop by a finite directed cycle preserves the possibility of paradox. This suggests asking whether the Yablo digraph plays an analogous role among acyclic digraphs.

Beringer and Schindler \cite[Conj.~4.24]{BS} formulate such a conjecture for sentences in first-order arithmetic with a truth predicate. Beringer \cite[Conj.~2.8.1]{Beringer} formulates a more general version in terms of arbitrary Boolean networks. In the latter setting, the conjecture says that every dangerous acyclic digraph contains $\Y$ as a finitary minor. This was a particularly promising conjecture because it would extend the finite characterization: every dangerous digraph would contain either a subdivision of the liar graph or a finitary inflation of the Yablo digraph (obtained by replacing each vertex by a finite set of vertices). We define the latter notion in Section~2. Beringer proves that the presence of a directed cycle or a finitary Yablo minor is sufficient for danger \cite[Cor.~4.3.4]{Beringer}, and that the converse holds for normal digraphs with at most countably many ends \cite[Thm.~5.4.6]{Beringer}. Hsiung \cite{Hsiung} establishes necessary conditions on reference digraphs of non-self-referential paradoxes in first-order arithmetic with a truth predicate, including the existence of infinitely many vertices of infinite out-degree.

In the present note we construct a countable dangerous acyclic digraph that contains no finitary Yablo minor, thereby providing a counterexample to the conjecture.

We also consider conjectures concerning finite character and kernels. Finally, in Section~\ref{sec:ends}, we prove that the conjecture concerning dangerous acyclic digraphs holds whenever there are at most countably many ends, without the normality assumption. Our proof adapts the method of the recent kernel theorem of \cite{DW}, which establishes kernel-perfectness for parity-safe digraphs with at most countably many ends.

\section{Definitions and the conjectures}

$2=\{0,1\}$. 
Given a digraph $G=(V,E)$, write $v\to w$ for $(v,w)\in E$ and $\out_G(v)=\{w:v\to w\}$ for the set of successors (out-neighbours) of $v$. A vertex with no successors is a \emph{sink}; a vertex with no incoming arcs is a \emph{source}. For $U\subseteq V$, $G[U]$ denotes the \emph{induced subdigraph}, containing precisely the arcs of $G$ with both endpoints in $U$. A \emph{directed path} is a finite sequence of distinct vertices with an arc from each vertex to the next; there are paths of length zero here. A \emph{directed cycle} is a finite sequence $v_0,\ldots,v_m$ with $m>0$, $v_m=v_0$, arcs $v_i\to v_{i+1}$ for $i<m$, and $v_0,\ldots,v_{m-1}$ distinct (a loop is a cycle of length one). A digraph is \emph{acyclic} if it has no directed cycle. A \emph{ray} is a one-way infinite directed path $r_0\to r_1\to\cdots$ with distinct vertices. 

\begin{definition}[Boolean networks]\label{def:network}\cite[Def.~2.3.1]{Beringer}
A \emph{Boolean network} on $G$ is a family of functions $f_v:2^{\out_G(v)}\to 2$ ($v\in V$). Equivalently, it is a map $\Phi:2^V\to 2^V$ given by $\Phi(x)_v=f_v(x\restriction\out_G(v))$, where $x_v=x(v)$. 

An assignment $x\in 2^V$ is a \emph{fixed point} if

\begin{equation}\label{eq:fixed}
x_v=f_v(x\restriction\out_G(v))\qquad(v\in V).
\end{equation}

A network is called \emph{paradoxical} if it has no fixed point. A digraph is \emph{dangerous} if there is a paradoxical network on it, and \emph{safe} otherwise.
\end{definition}


\paragraph{Examples.} On the graph $u\to v$, the equations $x_u=1-x_v$ and $x_v=0$ have the unique fixed point $(x_u,x_v)=(1,0)$. On the graph with both arcs $u\to v$ and $v\to u$, the equations $x_u=x_v$ and $x_v=1-x_u$ have no fixed point. The liar and Yablo's paradox are also Boolean networks, as the equations in Section~1 show.

\begin{figure}[htbp]
\centering
\begin{minipage}[t]{.46\linewidth}
\centering
\begin{tikzpicture}[every node/.style={vert,minimum size=11mm}]
\node[fill=sara!25,draw=sara!80!black,line width=.8pt,font=\sffamily\Large] (s) at (0,0) {S};
\node[fill=white,draw=gray,line width=.8pt,font=\sffamily\Large] (d) at (2.7,0) {D};
\draw[arc] (s)--(d);
\end{tikzpicture}
\caption{The DeroSara example: a digraph with a single arc.}\label{fig:deronsara}
\end{minipage}\hfill
\begin{minipage}[t]{.46\linewidth}
\centering
\begin{tikzpicture}[every node/.style={vert,minimum size=11mm}]
\node[fill=lize!40,draw=lize!75!black,line width=.8pt,font=\sffamily\Large] (l) at (0,0) {L};
\node[fill=ange!20,draw=ange,line width=.8pt,font=\sffamily\Large] (a) at (2.7,0) {A};
\draw[arc] (l) to[bend left=35] (a);
\draw[arc] (a) to[bend left=35] (l);
\end{tikzpicture}
\caption{The LizeAnge cycle: a directed $2$-cycle.}\label{fig:lizean}
\end{minipage}
\end{figure}

A less immediate finite example is Lan Wen's paradox \cite[p.~44]{Wen}; see also \cite{Hsiung2017}. It consists of three Boolean equations

\[
x_1=x_2\land\neg x_3,\qquad
x_2=\neg x_1\lor x_3,\qquad
x_3=x_1\land x_2.
\]

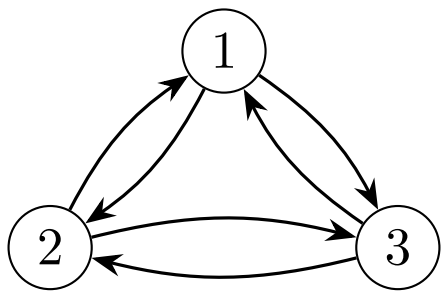
\begin{figure}[htbp]
\centering
\begin{tikzpicture}
\node[vert] (a) at (0,1.3) {$1$}; \node[vert] (b) at (-1.15,0) {$2$}; \node[vert] (c) at (1.15,0) {$3$};
\foreach \i/\j in {a/b,b/a,a/c,c/a,b/c,c/b}{\draw[arc] (\i) to[bend left=14] (\j);}
\end{tikzpicture}
\caption{The digraph of Lan Wen's paradox.}\label{fig:wen}
\end{figure}

The underlying digraph has an arc in each direction between each pair of distinct vertices (Figure~\ref{fig:wen}). If $x_1=0$, the second and third equations give $x_2=1$ and $x_3=0$, so the first gives $x_1=1$. If $x_1=1$, the first equation requires $x_2=1$ and $x_3=0$, whereas the third requires $x_3=1$. Thus this network is paradoxical.

For finite digraphs the characterization of danger is particularly simple: a finite digraph is dangerous if and only if it contains a directed cycle \cite{RRM}. On an acyclic finite digraph, the equations can be solved successively, starting with sinks. Conversely, on a directed cycle one can require each vertex to have the same value as its successor, except for one vertex whose value must be the negation of its successor's value. The equations are then inconsistent.

The existence of a ray alone does not imply danger. On the graph with precisely the arcs $n\to n+1$, each equation involves only finitely many variables; the compactness argument following Lemma~\ref{lem:finite} gives a fixed point for every network on this graph.

\begin{definition}[Absolute finite solvability and finite character]\label{def:finite}\cite[Defs.~2.6.12, 2.6.15]{Beringer}
A network is \emph{absolutely solvable} on a finite set $U\subseteq V$ if for every assignment $b\in 2^{V\setminus U}$ there exists $a\in 2^U$ such that the combined assignment $a\cup b$ satisfies \eqref{eq:fixed} at every vertex of $U$. The digraph $G$ has \emph{finite character} if every network absolutely solvable on all finite sets has a fixed point; otherwise it has \emph{infinite character}.
\end{definition}

\begin{example}
Consider the Boolean network given by

\[
x_1=x_2\land\neg x_3,\qquad
x_2=\neg x_1,\qquad x_3=1.
\]

The assignment $(0,1,1)$ is a fixed point, so every
finite subsystem is solvable. However, the network
is not absolutely finitely solvable. Given
$U=\{1,2\}$ and the exterior value $x_3=0$,
the equations at the vertices in $U$ become

\[
x_1=x_2,\qquad x_2=\neg x_1,
\]

which have no solution.

Conversely, Yablo's network is absolutely finitely
solvable but has no fixed point. Given any finite
set of indices and any assignment to the remaining
variables, the equations at those indices can be
solved in decreasing order. Thus the Yablo digraph
has infinite character.
\end{example}

Every finite digraph has finite character: absolute solvability on the whole vertex set already implies a fixed point. Yablo's equations, by Lemma~\ref{lem:finite}, give an example of infinite character.


\begin{lemma}\label{lem:finite}
Every Boolean network on an acyclic digraph is absolutely solvable on every finite set. Consequently, an acyclic digraph is safe if and only if it has finite character.
\end{lemma}

\begin{proof}
Given a finite $U$ and an assignment outside $U$, consider the induced subdigraph $G[U]$. Since $G[U]$ is finite and acyclic, it has a sink if nonempty. Repeatedly remove a sink, obtaining an ordering in which each vertex's successors in $U$ occur earlier than that vertex. At each step all inputs are known, so set the vertex equal to the value of its function. This gives a solution on $U$ for the given assignment outside $U$. The equivalence follows from Definition~\ref{def:finite} and the definition of safety.
\end{proof}

The hypothesis of absolute solvability is stronger than merely having every finite collection of equations satisfiable. Also, arbitrary infinitary Boolean functions need not have closed fixed-point constraints in $2^V$, so ordinary compactness is not applicable to all networks. By contrast, if each function depends on finitely many inputs, its equation defines a clopen subset of $2^V$; absolute finite solvability then gives the finite intersection property, and compactness yields a fixed point.

\begin{definition}[Finitary Yablo minor]\label{def:minor}
We say that $\Y$ is a \emph{finitary minor} of $G$, written $\Y\minor G$, if there is a subdigraph $J\subseteq G$ whose vertex set is partitioned into nonempty finite sets $C_0,C_1,\ldots$ such that:

\begin{enumerate}[label=(\roman*),nosep]

\item for distinct $m,n$, there is an arc of $J$ from $C_m$ to $C_n$ exactly when $m<n$;
\item for each $n>0$, every vertex of $C_n$ receiving an arc from another block can reach, inside $J[C_n]$, every vertex of $C_n$ sending an arc to another block;
\item every $J[C_n]$ is weakly connected (connected after forgetting directions), and for $C_0$ every source of $J[C_0]$ can reach every vertex of $C_0$ sending an arc to another block.
\end{enumerate}
\end{definition}

This is the specialization of the finitary inflation/minor definition of \cite[Defs.~2.7.9--2.7.15]{Beringer} to $\Y$. To exclude a minor we only use the necessary conditions (i) and (ii). Thus the proof also excludes the earlier finitary minor of \cite{BS}, which satisfies (i) and (ii). For example, $\Y$ is its own finitary minor, taking $C_n=\{n\}$. More generally, take vertices $a_n,b_n$ for $n\in\N$, with arcs $a_n\to b_n$ and $b_m\to a_n$ whenever $m<n$. The sets $C_n=\{a_n,b_n\}$ witness a finitary Yablo minor. This example contains no copy of $\Y$ as a subdigraph: every arc goes between the two sets $\{a_n:n\in\N\}$ and $\{b_n:n\in\N\}$, whereas $\Y$ has a triangle after directions are forgotten.

\begin{definition}[Kernels and skeletons]
A \emph{kernel} of $G$ is a set $K\subseteq V$ such that no arc joins two members of $K$, and every vertex outside $K$ has an arc to some member of $K$. A \emph{skeleton} of $G$ is an inclusion-maximal acyclic spanning subdigraph: it has vertex set $V$, and adding any omitted arc creates a directed cycle.
\end{definition}

For example, on $u\to v$ the unique kernel is $\{v\}$, and on a directed two-cycle either singleton is a kernel. The Yablo digraph has no kernel, as the following equivalence and \eqref{eq:yablo} show. The two orientations of the single edge of a directed two-cycle (each retaining just one arc) are its two skeletons.

\begin{figure}[htbp]
\centering
\begin{minipage}[t]{.46\linewidth}
\centering
\begin{tikzpicture}[every node/.style={vert,minimum size=11mm}]
\node[fill=black!92,draw=gray,line width=.8pt,text=white,font=\sffamily\Large] (k) at (0,0) {0};
\node[fill=white,draw=gray,line width=.8pt,font=\sffamily\Large] (n) at (2.7,0) {1};
\draw[{Stealth[length=2mm]}-{Stealth[length=2mm]},gray,semithick] (k)--(n);
\end{tikzpicture}
\caption{The ChroNoiR network: a directed $2$-cycle.}\label{fig:chronoir}
\end{minipage}\hfill
\begin{minipage}[t]{.46\linewidth}
\centering
\begin{tikzpicture}[every node/.style={vert,minimum size=11mm}]
\foreach \j in {0,1}{
  \node[fill=saku!25,draw=saku!85!black,line width=.8pt,font=\sffamily\Large] (s\j) at (0,-\j*1.35) {S};
  \node[fill=yui!35,draw=yui!80!black,line width=.8pt,font=\sffamily\Large] (y\j) at (2.7,-\j*1.35) {Y};
}
\draw[arc] (s0)--(y0);
\draw[arc] (y1)--(s1);
\end{tikzpicture}
\caption{The SakuYui skeletons: the two skeletons of a directed $2$-cycle.}\label{fig:sakuyui}
\end{minipage}
\end{figure}

Membership indicators $x_v=\mathbf 1_K(v)$ satisfy the kernel condition exactly when

\begin{equation}\label{eq:nor}
 x_v=\operatorname{NOR}(x_w:w\in\out_G(v)),
\end{equation}

where the NOR operation equals $1$ if and only if all its inputs equal $0$, including the case of an empty input set. To see the equivalence, a member of $K$ has no successor in $K$ by independence; a nonmember has a successor in $K$ by absorption. Conversely, the two directions of \eqref{eq:nor} give precisely these conditions.

\paragraph{The conjectures.} With these definitions, the relevant implications proposed in \cite[\S2.8]{Beringer} are:

\begin{description}[leftmargin=2.35cm,labelwidth=2.1cm,labelsep=0.25cm,style=multiline,font=\normalfont\bfseries]

\item[A (2.8.1)] An acyclic digraph without a finitary Yablo minor is safe.
\item[D (2.8.4)] A digraph without a finitary Yablo minor has finite character.
\item[W (2.8.11)] A digraph without an odd directed cycle or a finitary Yablo minor has a kernel.
\item[C (2.8.13)] A digraph without an odd directed cycle or an odd finitary inflation of $\Y$ has a kernel.
\end{description}

For Conjecture C, an \emph{odd finitary inflation} of $\Y$ is one for which the partition witnessing the inflation can be chosen so that every directed path inside a block from an inward-boundary vertex to an outward-boundary vertex has even length \cite[Defs.~2.7.18--2.7.19]{Beringer}. For $C_0$ the \emph{inward-boundary} consists of the sources; for other blocks it consists of vertices receiving arcs from other blocks. The \emph{outward-boundary} consists of vertices sending arcs to other blocks. The terminology counts the extra inter-block arc, hence the reversal of parity. In particular $\Y$ itself is an odd finitary inflation, using singleton blocks. Excluding every finitary inflation excludes the odd ones. Beringer proves the converse of D in \cite[Thm.~4.3.10]{Beringer}: a digraph with a finitary Yablo minor has infinite character. He also extends Richardson's theorem to digraphs of finite character: such a digraph is strongly kernel-perfect (every subdigraph has a kernel) if and only if it contains no odd directed cycle \cite[Thm.~2.6.30]{Beringer}. By Lemma~\ref{lem:finite}, D implies A. Since kernels are fixed points of particular Boolean networks, safety implies existence of a kernel. 

\section{The countable tree of fibres}

Let $T=\N^{<\omega}$ be the set of finite sequences of natural numbers, including the empty sequence $\varnothing$. For $s\in T$ and $i\in\N$ let $s\cat i$ denote the sequence obtained by appending $i$. Let $|s|$ be its length. Define $G$ by

\begin{equation}\label{eq:graph}
 V(G)=\{v_{s,k}:s\in T,\ k\in\N\},\qquad
 v_{s,k}\to v_{t,j}\ \Longleftrightarrow\ t=s\cat i\text{ for some }i\ge\lfloor k/2\rfloor.
\end{equation}

\begin{figure}[htbp]
\centering
\begin{tikzpicture}[scale=.95,every node/.style={transform shape}]
\foreach \i in {0,1,2,3,4,5}{\node[vert,minimum size=5mm] (p\i) at (\i*.75,2.25) {$\i$};}
\node (pmore) at (4.5,2.25) {$\cdots$};
\node[fibre,fit=(p0)(pmore),label=above:$B_s$] (parent) {};
\foreach \i in {0,1,2}{
  \node[draw,rounded corners,minimum width=1.4cm,minimum height=.65cm] (c\i) at (\i*2.05,0) {$B_{s\cat\i}$};
}
\node at (5.25,0) {$\cdots$};
\foreach \k in {0,1,2,3,4,5}{\foreach \i in {0,1,2}{\pgfmathtruncatemacro{\threshold}{int(\k/2)}\ifnum\i<\threshold\relax\else\draw[arc,gray!80] (p\k.south) -- (c\i.north);\fi}}
\end{tikzpicture}

\caption{The first three child fibres of $B_s$.}\label{fig:fibres}
\end{figure}
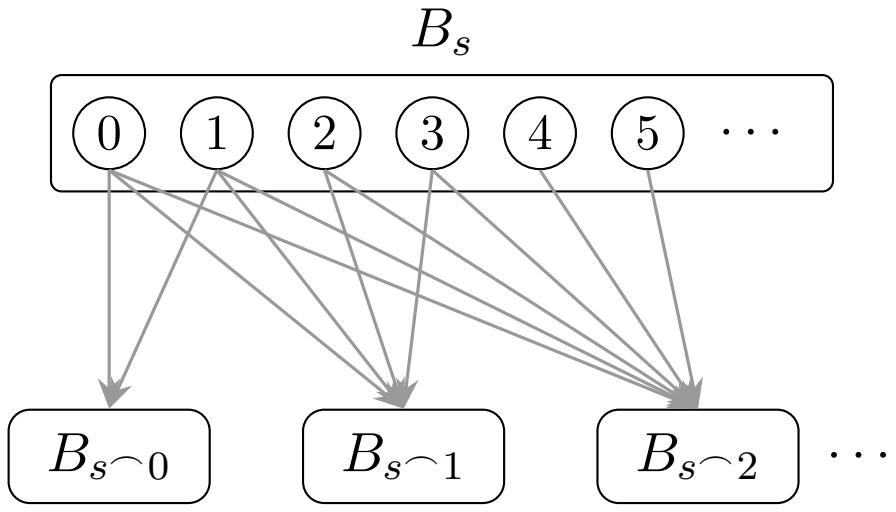

There is no restriction on $j$. Write $B_s=\{v_{s,k}:k\in\N\}$. In words, each pair of vertices $v_{s,2i}$ and $v_{s,2i+1}$ has arcs to all vertices in child fibres numbered $i,i+1,\ldots$ and to no other fibre. Conversely, only the $2i+2$ vertices $v_{s,0},\ldots,v_{s,2i+1}$ in a parent fibre can send arcs into $B_{s\cat i}$ (Figure~\ref{fig:fibres}).

The vertex set is countable, since $\N^{<\omega}$ is a countable union of countable sets. Each arc increases the depth $|s|$ by exactly one, so $G$ is acyclic. Every vertex has infinite out-degree. Infinite out-degree alone does not imply danger.

\subsection{A separator criterion for excluding Yablo minors}

\begin{definition}[Finite separators for ray tails]\label{def:separate}
A digraph has property (S) if for every vertex $u$ and every ray $R=(r_0,r_1,\ldots)$, there exist an integer $M$ and a finite set $F\subseteq V\setminus\{u\}$ such that every directed path from $u$ to $r_n$, for $n\ge M$, meets $F$. The assertion is vacuous for unreachable endpoints.
\end{definition}

For example, the successor ray $0\to1\to2\to\cdots$ has (S): for $u=k$, every path to a vertex numbered greater than $k$ meets $\{k+1\}$. The Yablo digraph does not have (S), since the one-edge paths from $0$ to the positive integers cannot all be met, even eventually, by a finite set avoiding $0$.

\begin{lemma}\label{lem:fan}
If a digraph has property (S), then it has no finitary Yablo minor.
\end{lemma}

\begin{proof}
Suppose $J$ and $(C_n)_{n\in\N}$ witness a minor as in Definition~\ref{def:minor}. For each $n\ge 1$ choose a cross-block edge $b_n\to a_{n+1}$ with $b_n\in C_n$ and $a_{n+1}\in C_{n+1}$. For $n\ge2$, the vertex $a_n$ can reach $b_n$ inside $J[C_n]$. Choose a simple such path (of length zero if the endpoints coincide). Starting at $b_1$ and joining these paths with the chosen edges produces a ray $R$: each path is simple and distinct blocks are disjoint.

As $C_0$ is finite and has an edge to every $C_n$ with $n\ge1$, some vertex $u\in C_0$ has an edge to infinitely many such blocks. For each of these blocks with $n\ge2$, choose an edge from $u$ into $C_n$, followed by a path inside $C_n$ to $b_n$. These paths intersect one another only at $u$. Their endpoints $b_n$ occur arbitrarily far along $R$, as the ray visits the blocks in increasing order. By (S), there is a finite set not containing $u$ that meets every path to a sufficiently late endpoint. Infinitely many pairwise disjoint paths off $u$ cannot all meet such a set, a contradiction.
\end{proof}

\begin{lemma}\label{lem:Gsep}
The graph $G$ of \eqref{eq:graph} has property (S).
\end{lemma}

\begin{proof}
Along any ray, the successive fibre indices extend one another by exactly one entry. Thus a ray determines a unique infinite branch $\alpha\in\N^\N$ whose finite initial segments include all these indices. Given $u=v_{t,k}$, choose a depth $d>|t|$ large enough that the ray visits the fibres indexed by $s=\alpha\restriction d$ and $s\cat i=\alpha\restriction(d+1)$, where $i=\alpha(d)$. Consider

\[
 F=\{v_{s,\ell}:0\le\ell\le 2i+1\}.
\]

The set is finite and excludes $u$ by depth. Any directed path starting at $u$ and reaching a fibre whose index extends $s\cat i$ must, at depth $d$, visit $B_s$, and its next vertex must belong to $B_{s\cat i}$. By the edge rule the depth-$d$ vertex belongs to $F$. If no such path exists, (S) holds vacuously. Every sufficiently late vertex of the ray lies in a fibre whose index extends $s\cat i$, giving property (S).
\end{proof}

\begin{corollary}\label{cor:Gminor}
$\Y\notminor G$.
\end{corollary}

\begin{proof}
Apply Lemmas~\ref{lem:fan} and \ref{lem:Gsep}.
\end{proof}

\section{A fixed-point-free Boolean network}

The pair of vertices with indices $2i$ and $2i+1$ in a fibre has access only to the child fibres numbered $j\ge i$. We need a way to encode a sequence of natural numbers in binary coordinates subject to this restriction. The code must also allow us to recover a number strictly larger than at least one entry of the original sequence.

\begin{lemma}[Coding by tails]\label{lem:coding}
There are maps $F:\N^\N\to 2^\N$ and $h:2^\N\to\N$ with the following properties:

\begin{enumerate}[label=(\alph*)]

\item if $a_j=a'_j$ for all $j\ge i$, then $F(a)_{2i}=F(a')_{2i}$ and $F(a)_{2i+1}=F(a')_{2i+1}$;
\item for every $a\in\N^\N$ there is an $i$ such that $h(F(a))>a_i$.
\end{enumerate}
\end{lemma}

\begin{proof}
Let $a\sim b$ mean eventual equality: $a_j=b_j$ for all sufficiently large $j$. This is an equivalence relation. By the axiom of choice select one representative from each equivalence class and write $\rho(a)$ for the representative of $[a]_\sim$. In particular, $\rho(a)\sim a$, and $a\sim a'$ implies $\rho(a)=\rho(a')$.

For $b\in\N^\N$ define the unary code

\[
 E(b)=1^{b_0}0\,1^{b_1}0\,1^{b_2}0\cdots\in 2^\N.
\]

Here $1^m$ denotes a string of $m$ consecutive ones, including the empty string when $m=0$. For instance,
\begin{equation}\label{eq:nijisanji}
E((2,4,3,4,0,0,\ldots))=110\,11110\,1110\,11110\,00\cdots.
\end{equation}
\begin{figure}[htbp]
\centering
\begin{tikzpicture}[x=1cm,y=1cm]
\foreach \n/\x/\c in {2/0/nijiorange,4/1.65/nijipink,3/3.5/nijiblue,4/5.35/nijigreen}{
  \node[font=\sffamily\bfseries\LARGE,text=\c] at (\x,1.35) {\n};
  \draw[-{Stealth[length=1.7mm]},gray,semithick] (\x,.95)--(\x,.70);
  \foreach \j in {0,...,\n}{
    \pgfmathsetmacro{\xx}{\x+(.30*(\j-\n/2))}
    \ifnum\j=\n\relax
      \node[rounded corners=1.5pt,fill=gray!12,minimum size=2.7mm,inner sep=1pt,font=\sffamily\scriptsize] at (\xx,.42) {0};
    \else
      \node[rounded corners=1.5pt,fill=\c,text=white,minimum size=2.7mm,inner sep=1pt,font=\sffamily\scriptsize\bfseries] at (\xx,.42) {1};
    \fi
  }
}
\node[font=\large] at (2.675,-.28) {$110\,11110\,1110\,11110\,00\cdots$};
\end{tikzpicture}
\caption{Unary coding of $(2,4,3,4,0,0,\ldots)$.}\label{fig:nijisanji}
\end{figure}
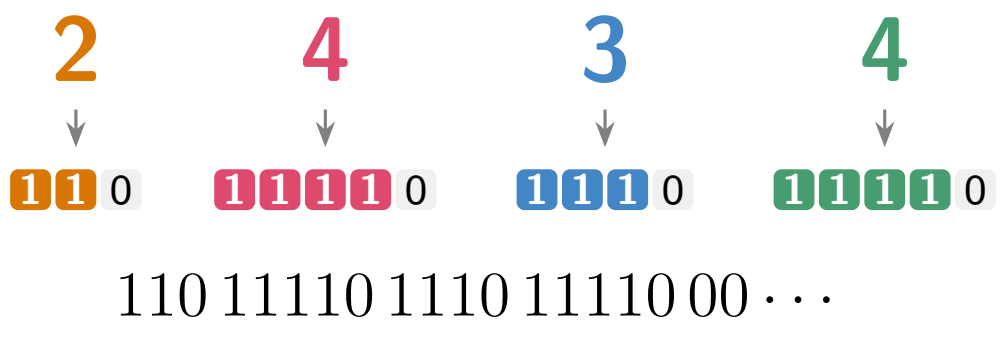
 The image consists of exactly the binary sequences with infinitely many zeros, since the numbers of ones before successive zeros uniquely recover $b$. Define

\begin{equation}\label{eq:F}
 F(a)_{2i}=\mathbf 1_{\{a_i=\rho(a)_i\}},\qquad F(a)_{2i+1}=E(\rho(a))_i.
\end{equation}

For (a), agreement from $i$ onwards gives both $a_i=a'_i$ and $\rho(a)=\rho(a')$, so the two output coordinates agree. Notice that the odd coordinate need not read any finite segment of $a$: it reads the eventual-equality class, which is determined by every tail.

For an arbitrary $z\in 2^\N$, let $z^{\mathrm{odd}}=(z_{2i+1})_{i\in\N}$. If this sequence is in the range of $E$ and at least one even coordinate of $z$ is one, decode $b=E^{-1}(z^{\mathrm{odd}})$ and put

\begin{equation}\label{eq:h}
 h(z)=b_m+1,\qquad m=\min\{i:z_{2i}=1\}.
\end{equation}

In all other cases put $h(z)=0$. This defines a total natural-valued function. If $z=F(a)$, then its odd subsequence codes $\rho(a)$, and since $a\sim\rho(a)$ there are infinitely many even coordinates equal to one. For the least corresponding $m$, $a_m=\rho(a)_m$. Hence $h(F(a))=a_m+1>a_m$, proving (b).
\end{proof}

\begin{theorem}\label{thm:A}
There exists a countable acyclic dangerous digraph without a finitary Yablo minor. In fact, the digraph $G$ of \eqref{eq:graph} has these properties and has infinite character. Thus Conjectures A and D of \cite{Beringer} are false for arbitrary Boolean networks.
\end{theorem}

\begin{proof}
For an assignment $x\in 2^{V(G)}$ write $x_s=(x_{v_{s,k}})_{k\in\N}\in 2^\N$. Impose the system of equations

\begin{equation}\label{eq:network}
 x_s=F\bigl((h(x_{s\cat i}))_{i\in\N}\bigr)\qquad(s\in T).
\end{equation}

This is an abbreviation for one Boolean equation at each $v_{s,k}$. To verify that these equations define a network on $G$, consider a coordinate $k=2i$ or $2i+1$. By Lemma~\ref{lem:coding}(a), the coordinate $F(\cdot)_k$ depends only on inputs numbered $j\ge i$. Each such input is a function of the child fibre $B_{s\cat j}$, exactly as permitted by \eqref{eq:graph}. More explicitly, from an assignment on the out-neighbourhood one can compute these $h$-values, fill the missing initial $i$ entries of the natural sequence with zeros, and take the $k$th coordinate of $F$. By part (a) of the coding lemma, the choice of the initial entries does not affect the result. Thus each local Boolean function is total and well-defined.

Suppose $x$ is a fixed point. Define $n_s=h(x_s)\in\N$. By \eqref{eq:network} and Lemma~\ref{lem:coding}(b), for every $s$ there exists $i$ with

\begin{equation}\label{eq:descent}
 n_s>n_{s\cat i}.
\end{equation}

The nonempty subset $\{n_s:s\in T\}$ of $\N$ has a least element. Pick an $s$ realizing it. Equation \eqref{eq:descent} contradicts minimality. Equivalently, choosing a child of smaller rank repeatedly would give an infinite strictly descending sequence of natural numbers. Therefore no fixed point exists.

Acyclicity and countability were established in Section~3. Corollary~\ref{cor:Gminor} excludes the minor. Lemma~\ref{lem:finite} gives absolute finite solvability of this particular network and hence infinite character of $G$.
\end{proof}

\begin{remark}
The graph $G$ itself has a kernel: take all vertices in fibres of even depth. There is no arc between two such vertices, and each vertex at odd depth has a successor at even depth. Thus a dangerous acyclic digraph need not itself be kernelless. 
\end{remark}

\section{Finite character and skeletons
}

The first construction establishes failure of D even for acyclic graphs. A simpler counterexample to D, not using the selector in the coding lemma, is available if cycles are allowed.

\begin{theorem}\label{thm:star}
The countably infinite bidirected star $S$, with centre $c$ and leaves $u_n$ ($n\in\N$), has infinite character, has no ray and has no finitary Yablo minor. Every skeleton of $S$ is safe and therefore has finite character.
\end{theorem}

\begin{proof}
The arcs of $S$ are precisely $c\to u_n$ and $u_n\to c$ (Figure~\ref{fig:star}).

\begin{figure}[htbp]
\centering
\begin{tikzpicture}
\node[vert] (c) at (0,0) {$c$};
\foreach \i/\a in {0/150,1/90,2/30,3/-30,4/-90}{\node[vert] (u\i) at (\a:1.5cm) {$u_\i$};\draw[arc] (c) to[bend left=12] (u\i);\draw[arc] (u\i) to[bend left=12] (c);}
\node at (-1.35,-.8) {$\cdots$};
\end{tikzpicture}

\caption{The countably infinite bidirected star $S$.}\label{fig:star}
\end{figure}
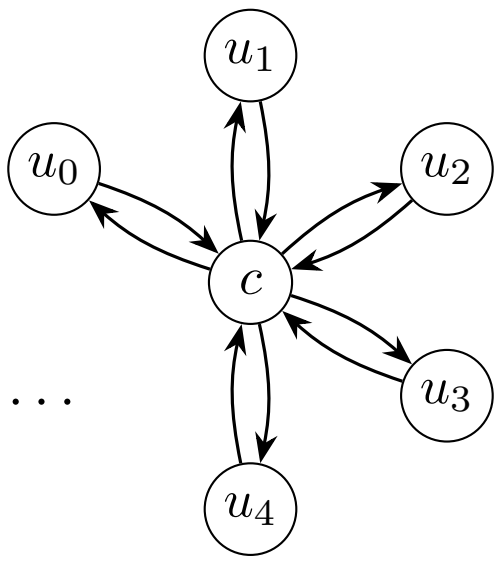
 Define

\begin{equation}\label{eq:star}
 x_{u_n}=x_c,\qquad x_c=1\ \Longleftrightarrow\ \{n:x_{u_n}=0\}\text{ is infinite}.
\end{equation}

If $x_c=0$ then every leaf is zero, so $x_c=1$. If $x_c=1$ then no leaf is zero, so $x_c=0$. So there is no fixed point.

Given a finite $U\subseteq V(S)$ and any assignment outside $U$, consider two cases. If $c\notin U$, set all leaves in $U$ equal to the given value of $c$. If $c\in U$, set $x_c=1$ exactly when infinitely many exterior leaves have value zero, and set every leaf in $U$ equal to $x_c$. Adding finitely many interior leaf values cannot change whether the set of zero leaves is infinite. Hence all the equations in $U$ are satisfied. In fact, these solutions are unique for each exterior assignment. Definition~\ref{def:finite} now yields infinite character.

Every arc meets $c$, so a simple directed path has at most two edges and no ray exists. Moreover, in any family of disjoint branch sets at most one contains $c$; between any other two sets there is no edge. This contradicts condition (i) of Definition~\ref{def:minor} for a Yablo minor.

Finally, a skeleton cannot contain both directions of any pair $c,u_n$, because this creates a $2$-cycle. It must contain at least one direction of each pair: if both are absent, adding either direction cannot create a cycle, as the leaf was isolated. Conversely, selecting one direction for every pair yields a maximal acyclic spanning subdigraph (no undirected cycle is available, and adding an opposite arc creates a $2$-cycle). In any such orientation, first solve the equations at leaves receiving an arc from $c$; these have no outgoing arcs. Then solve the equation at $c$, all of whose inputs are now known. Finally solve the equations at the leaves pointing to $c$. This produces a fixed point for an arbitrary network, proving safety and finite character.
\end{proof}

\begin{corollary}\label{cor:skeleton}
Question 2.6.27 of \cite{Beringer} has an affirmative answer: a digraph of infinite character can have a skeleton of finite character. The additional universal hypothesis of Theorem 2.8.7 of that dissertation, that every digraph of infinite character has a skeleton of infinite character, is false.
\end{corollary}

Beringer, immediately before his Theorem 2.8.7, asks whether the two kinds of skeleton can coexist in a single graph. The next construction answers that question as well.

\begin{proposition}\label{prop:mixed}
There is a countable digraph of infinite character with both a skeleton of finite character and a skeleton of infinite character.
\end{proposition}

\begin{proof}
Let $D$ have vertex set $\N$ and arcs $n+1\to n$ for all $n$ and $2i\to 2j$ for all $i<j$. On the even vertices impose Yablo equations \eqref{eq:yablo} with indices $2i$; on odd vertices impose the constant zero. These equations ignore the descending edges, so any fixed point would solve Yablo's equations, which is impossible. Given any finite set and any exterior assignment, assign its even vertices in decreasing order, and its odd vertices the constant zero. All internal equations hold. Thus $D$ has infinite character.

Let $D_0$ retain only the descending arcs. It is acyclic, and adding any omitted edge $2i\to2j$ creates a cycle using the descending path back to $2i$. Every network on $D_0$ can be solved recursively in increasing numerical order, so $D_0$ is a skeleton of finite character.

Let $D_1$ retain all even-to-even increasing arcs and the arcs $2i+1\to2i$. From an even vertex all outgoing arcs go to larger even vertices. Odd vertices have no incoming arcs. Thus $D_1$ is acyclic. Every omitted arc has the form $2i+2\to2i+1$; adding it creates the directed triangle

\[
 2i+2\to2i+1\to2i\to2i+2.
\]

So $D_1$ is also a skeleton. The same Yablo network on the even vertices and constant equations on the odd ones still defines a network on $D_1$ without a fixed point. Since $D_1$ is acyclic, Lemma~\ref{lem:finite} implies infinite character.
\end{proof}

\begin{figure}[htbp]
\centering
\begin{tikzpicture}[x=1.05cm,y=1cm]
\foreach \rid/\row/\name in {a/0/$D$,b/-1.7/$D_0$,c/-3.1/$D_1$}{
\node[anchor=east] at (-.5,\row) {\name};
\foreach \i in {0,1,2,3,4,5}{\node[vert] (m\rid-\i) at (\i,\row) {$\i$};}
\node at (5.7,\row) {$\cdots$};}
\foreach \rid in {a,b}{\foreach \i [evaluate=\i as \j using int(\i-1)] in {1,2,3,4,5}{\draw[arc] (m\rid-\i)--(m\rid-\j);}}
\foreach \rid in {a,c}{\foreach \i/\j in {0/2,2/4,0/4}{\draw[arc] (m\rid-\i) to[bend left=24] (m\rid-\j);}}
\foreach \i/\j in {1/0,3/2,5/4}{\draw[arc] (mc-\i)--(mc-\j);}
\end{tikzpicture}

\caption{The first six vertices of $D$ and its two skeletons $D_0,D_1$ in Proposition~\ref{prop:mixed}.}\label{fig:mixed}
\end{figure}
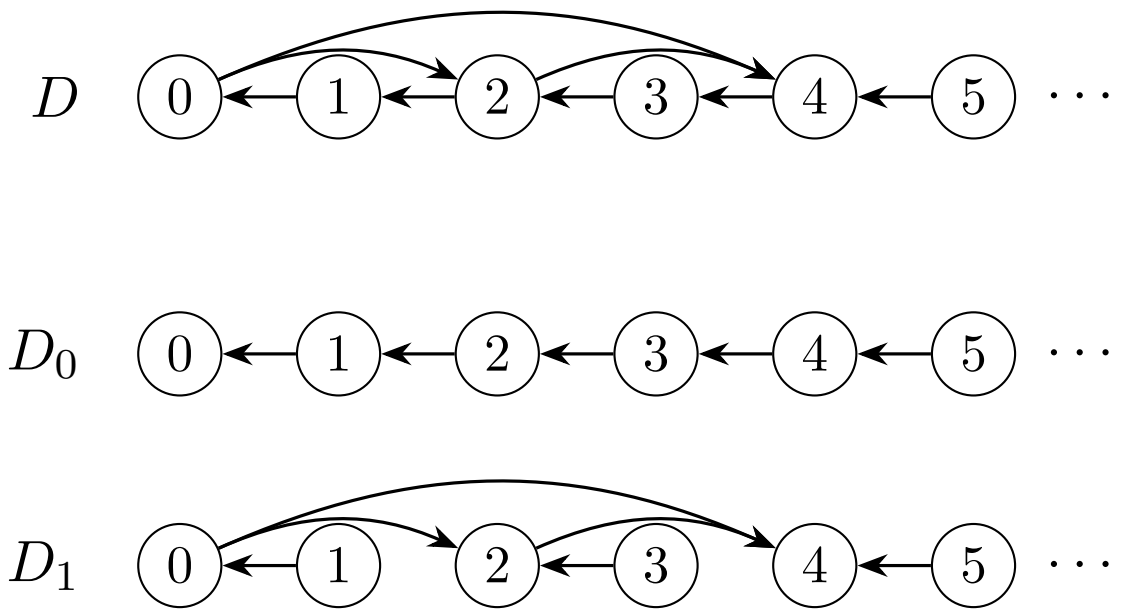

\section{From Boolean functions to kernelless digraphs}

Beringer already proves that Boolean networks admit characteristic digraphs whose kernels correspond to their fixed points \cite[Thm.~3.2.6 and Prop.~3.2.7]{Beringer}. Moreover, he proves that W implies A \cite[Thm.~3.4.2]{Beringer}, so the failure of W also follows from Theorem~\ref{thm:A}. We give a direct construction here: we replace each local Boolean equation by a family of NOR equations and prove that the resulting digraph still satisfies (S).

\begin{lemma}[NOR expansion]\label{lem:nor}\label{lem:nornis}
For any digraph $L$ equipped with local Boolean functions $f_v$, one can construct a digraph $H$ containing distinguished copies of the original vertices such that kernels of $H$ correspond bijectively to fixed points of the network on $L$. Every directed path between consecutive original vertices in $H$ has length two or three and projects to an arc of $L$.
\end{lemma}

\begin{proof}
For each $v\in V(L)$ and each input pattern $a\in 2^{\out_L(v)}$ with $f_v(a)=0$, introduce a distinct vertex $p_{v,a}$ and an arc $v\to p_{v,a}$. For every $w\in\out_L(v)$ with $a(w)=0$ add $p_{v,a}\to w$. For every $w\in\out_L(v)$ with $a(w)=1$ introduce a fresh vertex $q_{v,a,w}$ and arcs $p_{v,a}\to q_{v,a,w}\to w$. Delete all original arcs; the arcs just listed are the only arcs in $H$. All auxiliary vertices have distinct tags, and the construction also covers constant functions and empty successor sets (Figure~\ref{fig:nor}).

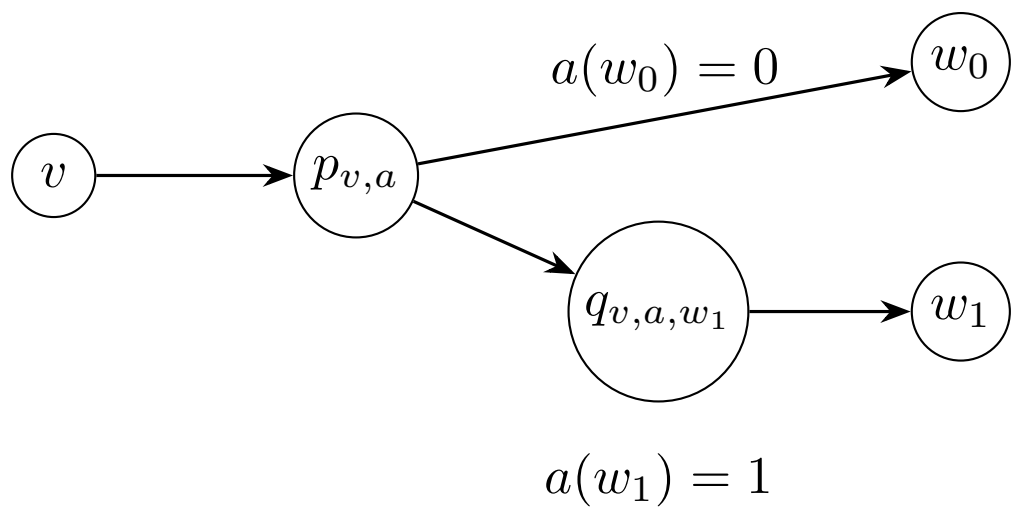
\begin{figure}[htbp]
\centering
\begin{tikzpicture}
\node[vert] (v) at (0,0) {$v$};
\node[vert] (p) at (2,0) {$p_{v,a}$};
\node[vert] (q) at (4,-.9) {$q_{v,a,w_1}$};
\node[vert] (w0) at (6,.75) {$w_0$};
\node[vert] (w1) at (6,-.9) {$w_1$};
\draw[arc] (v)--(p); \draw[arc] (p)--node[above,font=\small] {$a(w_0)=0$} (w0);\draw[arc] (p)--(q);\draw[arc] (q)--(w1);
\node[font=\small,below=2mm of q] {$a(w_1)=1$};
\end{tikzpicture}

\caption{Part of the NOR expansion for one input pattern $a$ with $f_v(a)=0$. }\label{fig:nor}
\end{figure}

Let $x$ be the indicator of a kernel of $H$. The equation at a $q$-vertex reads $x_{q_{v,a,w}}=1-x_w$. Consequently,

\begin{align*}
 x_{p_{v,a}}=1
 &\iff (\forall w\in\out_L(v))\ x_w=a(w),\\
 x_v=1
 &\iff (\forall a\in f_v^{-1}(0))\ x_{p_{v,a}}=0\\
 &\iff f_v(x\restriction\out_L(v))=1.
\end{align*}

The last equivalence follows because the actual input pattern lies in $f_v^{-1}(0)$ exactly when a corresponding $p$-vertex is one. Thus restriction of $x$ to the original vertices yields a fixed point. Conversely, for a fixed point on $L$, set each $q$-vertex to the negation of its target, and each $p$-vertex to the indicator of equality of its pattern and the actual input. These values are uniquely determined and satisfy all NOR equations, including at original vertices, proving the bijection.

The edge list shows that the only paths from one original vertex to the next have forms $v\to p_{v,a}\to w$ or $v\to p_{v,a}\to q_{v,a,w}\to w$. In either case $w\in\out_L(v)$, as claimed.
\end{proof}

\begin{theorem}\label{thm:W}
There exists an acyclic digraph $H$ of cardinality $2^{\aleph_0}$ with no kernel and no finitary Yablo minor. Consequently, Conjectures W and C of \cite{Beringer} are false in their unrestricted formulations.
\end{theorem}

\begin{proof}
Apply Lemma~\ref{lem:nor} to the network \eqref{eq:network} on $G$. Since this network has no fixed point by Theorem~\ref{thm:A}, $H$ has no kernel. Each original vertex has countably many successors, so there are at most $2^{\aleph_0}$ possible $p$-vertices per original vertex, and at most countably many $q$-vertices per $p$-vertex. Since $G$ is countable, $|V(H)|\le2^{\aleph_0}$.

Assign height $3|s|$ to an original vertex $v=v_{s,k}$, height $3|s|+1$ to each $p_{v,a}$, and height $3|s|+2$ to each $q_{v,a,w}$. Every arc strictly increases height: the original target belongs to a child fibre, so its height is $3|s|+3$. Thus $H$ is acyclic.

We prove property (S) for $H$. Given any vertex $u$ of $H$ (original or auxiliary) and any ray $R$, consider the original vertices on $R$. A path which starts at an auxiliary vertex must either terminate or reach an original vertex in at most two steps. Between consecutive original vertices there are at most two auxiliary vertices. Therefore $R$ has infinitely many original vertices, which by Lemma~\ref{lem:nor} form a ray in $G$ and determine a branch $\alpha\in\N^\N$ as in Lemma~\ref{lem:Gsep}.

Choose a depth $d$ so large that $3d$ exceeds the height of $u$ and $R$ visits original fibres $B_s$ and $B_{s\cat i}$, where $s=\alpha\restriction d$ and $i=\alpha(d)$. Let $F=\{v_{s,k}:0\le k\le2i+1\}$ be a finite set of original vertices. Every directed path from $u$ to a sufficiently late original vertex of $R$ has, among its consecutive original vertices, one in $B_s$ followed by one in $B_{s\cat i}$. Indeed its sequence of original vertices projects to a directed path in $G$, in which fibre indices increase by a single extension at each step. The initial auxiliary segment cannot bypass depth $d$ because the starting height is less than $3d$ and it can reach only the immediately following original layer. By \eqref{eq:graph}, the original vertex at depth $d$ lies in $F$. The same argument applies to paths ending at sufficiently late auxiliary vertices of $R$: append the one or two edges of $R$ needed to reach its next original vertex. This appended segment lies strictly above height $3d$, so the intersection with $F$ must already have occurred on the original path. Thus every path to a sufficiently late vertex of $R$ meets $F$, and $u\notin F$. This proves (S).

By Lemma~\ref{lem:fan}, $\Y\notminor H$. In particular $H$ contains no odd finitary inflation of $\Y$, and acyclicity excludes odd cycles. Since it has no kernel, both W and C fail.
\end{proof}

\begin{remark}
To complete the cardinality assertion of Theorem~\ref{thm:W}, we show that this expansion has at least continuum many vertices. To see this, the function at $v_{s,0}$ takes value zero on a child-rank sequence $a$ with $a_0\ne\rho(a)_0$: such a sequence exists by changing the first entry of any selected representative. Each value $n$ of $h$ has continuum many preimages. For $n=0$, take all even bits zero and arbitrary odd bits; for $n>0$, take the first even bit one and the odd bits coding a sequence $b$ with $b_0=n-1$, leaving all later even bits arbitrary. Thus after choosing child assignments with ranks $a_j$, varying the assignment in a single child fibre within its rank preimage gives continuum many falsifying inputs to $v_{s,0}$. Each gives a different $p$-vertex. This proves the lower bound claimed in Theorem~\ref{thm:W}. In particular this expansion does not give a countable kernelless example. It is not an edge subdivision in the usual sense: different gates can share an original target and branch to several targets. Thus the argument does not settle Conjecture B (Conjecture 2.8.8 of \cite{Beringer}), which concerns subdivisions and their subdigraphs.
\end{remark}

\section{Relation to other results and languages}

\subsection{The fan condition and kernels}

An \emph{infinite fan} from $u$ to a ray $R$ is an infinite family of positive-length directed paths from $u$ to distinct vertices of $R$ which intersect pairwise only at $u$. Property (S) excludes such fans: all but finitely many paths must meet a finite separator not containing $u$, which is impossible. In particular both $G$ and $H$ satisfy this fan condition.

Walicki's conjecture, discussed in \cite[Conj.~3.4.1]{Beringer}, predicts the existence of a kernel in digraphs without odd cycles and without rays on which infinitely many vertices have infinite fans to the ray. Notice that the term ``safe'' in this graph-theoretic sense differs from Beringer's use of the same term for digraphs on which every Boolean network has a fixed point. Theorem~\ref{thm:W} gives a counterexample to Walicki's conjecture at arbitrary cardinalities. For the terminology of \cite{DW}, number the vertices of a ray in order by $0,1,\ldots$. The type of a path ending at its $j$th vertex is the parity of the length of the path plus $j$. A fan is \emph{mixed} if it contains infinitely many paths of each type. A digraph is \emph{parity-safe} if it contains no odd cycle and no ray on which infinitely many vertices have mixed fans to that ray. A digraph is \emph{kernel-perfect} if every induced subdigraph has a kernel. Theorem~\ref{thm:W} also shows that the countability condition on ends in the parity-safe kernel-perfectness theorem of \cite[Thm.~1.2]{DW} cannot be omitted in general. That theorem applies only when the digraph has at most countably many ends.

Indeed, for each $\alpha\in\N^\N$, the vertices $v_{\alpha\restriction n,0}$ ($n\in\N$) form a ray in $G$. Distinct infinite sequences eventually have incomparable finite prefixes, and there are no directed paths between the corresponding ray tails in either direction. Thus these rays represent distinct ends under the mutual-reachability definition in \cite{DW}: two rays belong to the same end if, after deleting any finite set of vertices, there are paths in both directions between the rays. The vertex set of $G$ is countable but the set of ends is uncountable. The graph $H$ must also have uncountably many ends by \cite[Thm.~1.2]{DW}, since $H$ satisfies their parity-safety condition (the absence of all infinite fans is stronger) and has no kernel.

\subsection{Infinitary propositional languages}

The graph $G$ of Theorem~\ref{thm:A} is also the reference graph of a paradox in the sense of \cite{RRM}. Their language permits conjunctions indexed by arbitrary sets, with disjunctions defined by negation and conjunction. A sentence system consists of a set of sentence names and an assignment of a formula to each name. A truth assignment is acceptable if the value of each name agrees with the value of the formula assigned to it. Their reference graph has an arc from $p_v$ to $p_w$ exactly when $p_w$ occurs in the formula assigned to $p_v$.

Given a set $W$ of names and a Boolean function $f:2^W\to 2$, define

\begin{equation}\label{eq:dnf}
\theta_f=\bigvee_{a\in f^{-1}(1)}\ \bigwedge_{w\in W}\ell_{a,w},
\qquad
\ell_{a,w}=\begin{cases}p_w,&a(w)=1,\\\neg p_w,&a(w)=0.\end{cases}
\end{equation}

The inner conjunction is true precisely under the assignment $a$. Hence $\theta_f$ expresses $f$. Empty conjunctions and disjunctions are interpreted as truth and falsity. This is the functional-completeness argument of \cite[Sec.~1.3]{RRM}; see also the representation theorem in \cite[Thm.~3.5.10]{Beringer}.

For every $v\in V(G)$ assign to $p_v$ the formula

\[
\theta_{f_v}\land\bigwedge_{w\in\out_G(v)}(p_w\lor\neg p_w),
\]

where $f_v$ is the local function constructed in Section~4 and $W=\out_G(v)$ in \eqref{eq:dnf}. The additional conjuncts do not change its truth value but ensure that the names occurring in the formula are exactly the successors of $v$. Thus the reference graph is precisely $G$, not merely a subdigraph of $G$. An acceptable assignment for this sentence system would be a fixed point of the network, which does not exist. This proves the claim.

The result therefore applies to the original notion of dangerous reference graph in \cite{RRM} as well as Beringer's arbitrary Boolean networks. It disproves the proposed Yablo-minor characterization in this language.

\subsection{The first-order arithmetical language}

Conjecture 4.24 of \cite{BS} concerns reference graphs of sentences of first-order arithmetic with a truth predicate. 

Our construction does not settle the earlier conjecture. The arbitrary Boolean functions used here need not be expressible by first-order formulas.

Hsiung \cite{Hsiung} proves necessary conditions for such paradoxes; the question of a counterexample to Conjecture 4.24 remains open in this paper.

\section{Digraphs with countably many ends}\label{sec:ends}
We now prove (or strengthen) a positive result, Conjecture A holds for digraphs with at most countably many ends, without the normality assumption of \cite[Thm.~5.4.6]{Beringer}. The proof adapts the finite-port cover lemma and diagonal argument of \cite[Secs.~4--6]{DW}, which concern kernels, to arbitrary Boolean networks.
Write $u\leadsto v$ if there is a directed path from $u$ to $v$ (possibly of length zero), and $u\leadsto^+v$ if there is one of positive length. For $U\subseteq V(G)$, write
\[
\partial_G U=\{w\in V(G)\setminus U:\exists u\in U\ (u\to w)\}.
\]
We call this the \emph{external out-neighbourhood} of $U$. It consists of vertices outside $U$, unlike the inward- and outward-boundaries of a block in Definition~\ref{def:minor}. We omit the subscript when the ambient graph is clear. For example, if $a\to b\to c$ and $U=\{a,b\}$, then $\partial U=\{c\}$.

For rays $P,Q$ of $G$, write $P\preceq Q$ if every vertex of $P$ can reach some vertex of $Q$. This relation is reflexive and transitive. The equivalence classes under $P\sim Q$ iff $P\preceq Q$ and $Q\preceq P$ are the \emph{ends} of $G$. A ray and each of its tails belong to the same end. If $\operatorname{Cl}_G(P)=\{v:v\leadsto p\text{ for some }p\in P\}$, then $P\preceq Q$ iff $\operatorname{Cl}_G(P)\subseteq\operatorname{Cl}_G(Q)$: the forward implication follows by composing paths, and the converse follows since $P\subseteq\operatorname{Cl}_G(P)$. Thus these ends correspond exactly to the ends of \cite[Def.~5.3.2]{Beringer}.

In acyclic digraphs this equivalence also agrees with that of \cite[Def.~3.4]{DW}. Suppose $P\sim Q$ and let $F$ be any finite set of vertices. For every $f\in F$ that can reach $P$, choose a vertex $p_f$ of $P$ reachable from $f$. Choose $p$ on $P$ strictly after all these $p_f$ and outside $F$. By acyclicity, $p$ cannot reach any such $f$. Since $P\preceq Q$, there is a path from $p$ to $Q$. It cannot meet $F$, for any vertex of $F$ on it could reach $Q$ and hence $P$. Interchanging $P$ and $Q$ proves reachability in both directions in $G-F$. Conversely, if such paths exist after deletion of every finite set, delete the finite initial segment of $P$ preceding any given vertex $p$. Then a path from the remaining vertices of $P$ to $Q$ can be reached from $p$. This gives $P\preceq Q$, and the other direction follows in the same way.

\begin{lemma}\label{lem:cover}
Let $G$ be acyclic. If every vertex belongs to a set $U$ with finite $\partial_G U$ such that $G[U]$ is safe, then $G$ is safe.
\end{lemma}

\begin{proof}
First, every induced subdigraph of a safe digraph is safe: extend a network on the induced subdigraph to the full graph by using constant functions at the other vertices and letting the original functions ignore the additional inputs. A fixed point of this extension restricts to a fixed point of the original network.

Given a Boolean network on $G$, a \emph{solution table} on a set $U$ with finite $\partial U$ is a map $\sigma_U:2^{\partial U}\to 2^U$ such that $\sigma_U(b)\cup b$ satisfies the equations at all vertices of $U$ for every $b\in2^{\partial U}$. We additionally require that $\sigma_U(b)(u)$ depend only on the values of $b$ at vertices of $\partial U$ reachable from $u$ in $G$.

Suppose $U$ has such a table and $W$ has finite $\partial W$ with $G[W]$ safe. Let $H=U\cup W$, $F=\partial U\cap H$ and $X=F\cup\partial H$. Since $\partial H\subseteq\partial U\cup\partial W$, the set $X$ is finite. Also $\partial U\subseteq X$ and $X\cap U=\varnothing$. We construct a table on $H$ that extends the table on $U$ in the following sense: for each $b\in 2^{\partial H}$, writing $x=\sigma_H(b)\cup b$, we have
\begin{equation}\label{eq:tablecompat}
\sigma_H(b)\restriction U=\sigma_U(x\restriction\partial U).
\end{equation}

Temporarily assign values $c\in2^X$. Use the old table to determine the values $y_u(c)=\sigma_U(c\restriction\partial U)(u)$ at $u\in U$, and set $y_z(c)=c(z)$ for $z\in X$. Put $A=H\setminus(U\cup F)$ and, for $v\in A$, let $D(v)=\{z\in X:v\leadsto z\}$. Partition $A$ into the sets $A_S=\{v\in A:D(v)=S\}$ for $S\subseteq X$. If $v\in A_S$ and $v\to w$ with $w\in A_T$, then $T\subseteq S$. Thus we can solve the equations on these sets in order of increasing $|S|$.

For each $S$, all inputs outside $A_S$ to equations at vertices of $A_S$ are now known. They come from $X$, from $U$, or from groups $A_T$ with $T\subsetneq S$. These values depend only on $c\restriction S$: this is immediate for inputs in $X$, follows from the old table's reachability condition for inputs in $U$, and follows by induction for inputs in $A_T$. Since $A_S\subseteq W$, its induced subdigraph is safe. For each assignment on $S$, substitute the known values into the local equations on $A_S$ and choose a fixed point of the resulting network. Use this same choice for every $c$ with the same restriction to $S$. In this way we obtain values $y_v(c)$ satisfying the equations on $H\setminus F$ and depending only on the vertices of $X$ reachable from $v$.

It remains to satisfy the equations at $F$. For each $f\in F$, the right-hand side of its equation, after substituting the values $y_w(c)$, depends only on the values at vertices $z\in X$ with $f\leadsto^+z$. Indeed, each input is at a successor of $f$, and each value already chosen depends only on vertices reachable from that successor. Since $G$ is acyclic, $f$ cannot reach itself by a path of positive length. The relation $f\leadsto^+f'$ on $F$ is a strict partial order. Given any $b\in2^{\partial H}$, solve the equations on the finite set $F$ in reverse order of this relation, starting at maximal elements. This determines $c\in2^X$ extending $b$. Set $\sigma_H(b)(v)=y_v(c)$ for $v\in H$. All equations on $H$ hold. Every substituted value at a vertex of $F$ depends only on vertices of $\partial H$ reachable from it; composing paths shows that the same reachability condition holds for the new table on $H$. Equation~\eqref{eq:tablecompat} holds by construction.

The empty set has a solution table. Given any vertex of $G$, use the cover hypothesis to choose a set $U_0$ containing it and apply the preceding construction with $U=\varnothing$ and $W=U_0$. We now construct an increasing sequence $U_0\subseteq U_1\subseteq\cdots$, each with a solution table and finite external out-neighbourhood. Cover the finitely many vertices of $\partial U_n$ by finitely many sets from the hypothesis and apply the extension construction successively to those sets. Then $U_n\cup\partial U_n\subseteq U_{n+1}$, and the tables satisfy \eqref{eq:tablecompat} for successive sets. Indeed, this compatibility is transitive under extension, since each old boundary lies in the union of the new set and its boundary.

For each $n$ let $B_n=2^{\partial U_n}$. The tables give maps $\pi_n:B_{n+1}\to B_n$ by $\pi_n(b)=\sigma_{U_{n+1}}(b)\restriction\partial U_n$. There is a sequence $(b_n)_{n\in\N}$ with $\pi_n(b_{n+1})=b_n$: a finite compatible sequence can be constructed to any given length by choosing a value at the last level and applying the maps backwards, and the tree of finite compatible sequences is finitely branching. K\"onig's lemma gives an infinite branch. By \eqref{eq:tablecompat}, $\sigma_{U_{n+1}}(b_{n+1})\restriction U_n=\sigma_{U_n}(b_n)$. Their union is a solution on $D=\bigcup_n U_n$. Every successor of a vertex in $D$ belongs to $D$, since $U_n\cup\partial U_n\subseteq U_{n+1}$. In particular all the inputs of any equation at a vertex in $U_n$ already have their final values in $U_{n+1}$.

Finally, consider all partial solutions with domains containing every successor of each of their vertices, ordered by extension. The union of a chain is again such a solution: every equation at a vertex of the union has all its inputs in a single domain in the chain. Zorn's lemma gives a maximal partial solution on some domain $D$. If $D\ne V(G)$, substitute its values into the equations on $G'=G[V(G)\setminus D]$. The cover hypothesis still holds there: for every original covering set $U$, $U'=U\setminus D$ has $\partial_{G'}U'\subseteq\partial_G U$, and $G'[U']$ is an induced subdigraph of the safe graph $G[U]$. By the preceding countable construction there is a nonempty partial solution on a domain in $G'$ containing every successor in $G'$ of its vertices. Its union with the solution on $D$ extends the maximal partial solution, a contradiction. Hence $D=V(G)$.
\end{proof}


\begin{definition}\label{def:critical}
A vertex $q$ of $G$ is \emph{critical} if $G[U]$ is dangerous for every $U\subseteq V(G)$ containing $q$ and having finite $\partial_G U$.
\end{definition}

This is the analogue, for Boolean networks, of the essential vertices used for kernels in \cite[Sec.~5.2]{DW}. In an acyclic digraph a critical vertex has infinite out-degree, since otherwise the singleton containing it would be safe and have finite external out-neighbourhood. For example, every vertex of $\Y$ is critical: any set containing a vertex $q$ and having finite external out-neighbourhood contains all but finitely many successors of $q$, and those successors contain a copy of $\Y$. No vertex of the one-way successor ray is critical, since each singleton is safe and has finite external out-neighbourhood.

\begin{lemma}\label{lem:criticalray}
Every dangerous induced subdigraph of an acyclic digraph $G$ contains a ray passing through infinitely many critical vertices of $G$.
\end{lemma}
\begin{proof}
By Lemma~\ref{lem:cover}, every dangerous acyclic digraph has a critical vertex. If $J$ is an induced subdigraph of $G$, every critical vertex of $J$ is critical in $G$: any set $U$ witnessing that the vertex is not critical in $G$ restricts to a set $U\cap V(J)$ witnessing the same in $J$, since its external out-neighbourhood in $J$ is contained in $\partial_G U$ and its induced subdigraph is safe.

Given a dangerous induced subdigraph $J$, choose a critical vertex $q$ of $J$. Its reachable set $D=\{v:q\leadsto_J v\}$ has empty external out-neighbourhood in $J$, so $J[D]$ is dangerous. Also $J[D\setminus\{q\}]$ is dangerous. Otherwise any network on $J[D]$ could be solved by first solving the equations on $D\setminus\{q\}$ and then the equation at $q$, since acyclicity excludes arcs from $D\setminus\{q\}$ to $q$. Repeat the argument inside $J[D\setminus\{q\}]$, choosing a new critical vertex and joining $q$ to it by a positive-length path. Repetition gives a sequence of critical vertices, all critical in $G$, connected by positive-length paths in $J$. Their concatenation has no repeated vertices by acyclicity and hence is a ray.
\end{proof}

\begin{definition}\label{def:dom}
A vertex $q$ on a ray $R$ \emph{dominates} $R$ if there are infinitely many positive-length directed paths from $q$ to distinct vertices of $R$ that meet pairwise only at $q$ and meet $R$ only at their endpoints (including $q$).
\end{definition}

\begin{lemma}\label{lem:domminor}
If a ray in an acyclic digraph contains infinitely many vertices that dominate it, the digraph has a finitary Yablo minor.
\end{lemma}
\begin{proof}
This is one direction of \cite[Thm.~4.4.2]{Beringer}, where dominating vertices are called focal points. For completeness, choose such a vertex $q_0$ on $R$ and let $C_0=\{q_0\}$. Having constructed $C_0,\ldots,C_{n-1}$ and $q_0,\ldots,q_{n-1}$, for each $i<n$ choose a dominating path from $q_i$ to $R$ avoiding, apart from its start, all earlier blocks and the initial segment of $R$ up to $q_{n-1}$. This is possible because only finitely many paths in the corresponding fan can meet a given finite forbidden set off $q_i$. Choose a dominating vertex $q_n$ strictly after all the new endpoints on $R$. Let $C_n$ consist of the vertices of the new paths other than their starting vertices and the segment of $R$ from the earliest new endpoint to $q_n$. The sets are finite and disjoint; the new paths meet $R$ only at their endpoints. Retain just the arcs of the chosen paths and segments. There is an arc from each earlier block to $C_n$, all cross-block arcs go from earlier to later blocks, and every entry vertex of $C_n$ can reach $q_n$ within it. All outgoing cross-block arcs start at $q_n$. Each block is weakly connected because all its vertices reach $q_n$, and the source condition holds for the singleton $C_0$. Thus Definition~\ref{def:minor} is satisfied.
\end{proof}


\begin{lemma}\label{lem:excludeend}
Let $G$ be acyclic, let $Z$ have finite $\partial_G Z$, and let $q\in Z$ be a critical vertex lying on a ray $L$ that it does not dominate. Then there is a set $Z'\subseteq Z$ containing $q$, with finite $\partial_G Z'$, such that $G[Z']$ is dangerous, every vertex of $Z'$ is reachable from $q$ within $G[Z']$, and no ray of $G[Z']$ belongs to the end of $L$ in $G$.
\end{lemma}
\begin{proof}
There exists a finite set $F\subseteq V(G)\setminus\{q\}$ such that in $G-F$ there is no positive-length path from $q$ to $L\setminus\{q\}$. Otherwise, starting with the empty forbidden set and adding the vertices of each chosen path except $q$ to that set, we could recursively choose infinitely many pairwise disjoint paths off $q$ from $q$ to $L$. Truncating each at its first return to $L$ would show that $q$ dominates $L$.

Let $Z'$ be the set reachable from $q$ in $G[Z\setminus F]$. Then $\partial_G Z'\subseteq\partial_G Z\cup F$: any arc from $Z'$ to another vertex of $Z\setminus F$ would make that vertex reachable. Since $q$ is critical, $G[Z']$ is dangerous.

Suppose a ray $P$ of $G[Z']$ belongs to the end of $L$ in $G$. For every $f\in F$ that can reach $L$, the relation $L\preceq P$ gives a vertex $p_f$ of $P$ reachable from $f$. Choose $p$ on $P$ strictly after all such $p_f$ and different from $q$. By acyclicity, $p$ cannot reach any of these $f$. By $P\preceq L$, some path from $p$ reaches $L$, and no such path can meet $F$: a vertex of $F$ on it could reach $L$ and would therefore be one of the excluded vertices. The path from $q$ to $p$ in $G[Z\setminus F]$, followed by this path, gives a positive-length path in $G-F$ from $q$ to $L\setminus\{q\}$ (it cannot return to $q$ by acyclicity). This is a contradiction.
\end{proof}

\begin{theorem}\label{thm:ends}\label{thm:niji-ends}
Let $G$ be a dangerous acyclic digraph with no finitary Yablo minor. Every set $Z\subseteq V(G)$ containing a critical vertex and having finite external out-neighbourhood contains rays belonging to uncountably many distinct ends of $G$, each ray passing through infinitely many critical vertices of $G$.
\end{theorem}
\begin{proof}
Suppose the ends of $G$ represented by rays of $G[Z]$ passing through infinitely many critical vertices can be listed as $e_0,e_1,\ldots$ (repeating ends if there are finitely many). This set is nonempty by Lemma~\ref{lem:criticalray}, since $G[Z]$ is dangerous. Put $Z_0=Z$. Given $Z_n$, choose a ray $L_n$ in $G[Z_n]$ passing through infinitely many critical vertices, choosing one belonging to $e_n$ if such a ray exists. By Lemma~\ref{lem:domminor}, only finitely many vertices of $L_n$ dominate it. Choose a critical vertex $q_n$ sufficiently far along $L_n$ that it does not dominate $L_n$. Apply Lemma~\ref{lem:excludeend} to obtain $Z_{n+1}\subseteq Z_n$. This set contains $q_n$, has finite external out-neighbourhood and induces a dangerous subdigraph, and it contains no ray through infinitely many critical vertices belonging to $e_n$ (if none existed in $Z_n$, none can exist in its subset).

For $n>0$, every vertex of $Z_n$ is reachable from $q_{n-1}$ within $G[Z_n]$. After choosing $L_n$, take a path in $G[Z_n]$ from $q_{n-1}$ to a vertex of $L_n$ and choose $q_n$ strictly after that vertex. Thus the path followed by the intervening segment of $L_n$ joins $q_{n-1}$ to $q_n$ within $G[Z_n]$ and has positive length. Concatenating these paths gives a ray $R$ in $G[Z_0]$ by acyclicity. For every $n$, its tail starting at $q_n$ is contained in $G[Z_{n+1}]$ and passes through infinitely many critical vertices. That tail, and hence $R$, cannot belong to $e_n$. This contradicts the enumeration.
\end{proof}

\begin{corollary}\label{cor:ends}
Every dangerous acyclic digraph with at most countably many ends has a finitary Yablo minor. More generally, a digraph with at most countably many ends is dangerous if and only if it contains a directed cycle or has a finitary Yablo minor.
\end{corollary}
\begin{proof}
If a dangerous acyclic digraph has no such minor, apply Theorem~\ref{thm:ends} with $Z=V(G)$; a critical vertex exists by Lemma~\ref{lem:cover}. This gives uncountably many ends. The converse follows from the finite cycle argument in Section~2 and \cite[Cor.~4.3.4]{Beringer}, which shows that a digraph with a finitary Yablo minor is dangerous.
\end{proof}

Thus Corollary~\ref{cor:ends} extends \cite[Thm.~5.4.6]{Beringer}, which assumes normality (in the sense of his Definition~5.4.4). It also follows that an acyclic digraph with neither a kernel nor a finitary Yablo minor must have uncountably many ends, since the absence of a kernel implies danger. Thus W holds on acyclic digraphs with at most countably many ends. Conjecture B also holds on digraphs with at most countably many ends: if such a digraph is dangerous, Corollary~\ref{cor:ends} gives a directed cycle or a finitary Yablo minor, and \cite[Cor.~4.3.3]{Beringer} gives a subdivision that is not strongly kernel-perfect.

\section{Conclusion and further questions}

We have constructed a countable dangerous acyclic digraph without a finitary Yablo minor and an acyclic kernelless digraph of cardinality continuum with the same minor exclusion. These constructions and the bidirected star example refute Conjectures A, D, W and C of \cite{Beringer}. Corollary~\ref{cor:ends} proves that Conjecture A nevertheless holds for digraphs with at most countably many ends, extending Beringer's result for normal digraphs. The first example also answers the proposed Yablo-minor characterization negatively in the infinitary language of \cite{RRM}. Some questions remain:

\begin{enumerate}[label=(\arabic*)]

\item Does every countable acyclic digraph with no kernel have a finitary Yablo minor? By Corollary~\ref{cor:ends}, any counterexample must have uncountably many ends.
\item Does Conjecture B of \cite[Conj.~2.8.8]{Beringer} hold without the restriction on ends? That is, if every subdivision of a digraph is strongly kernel-perfect (every subdigraph has a kernel), must every Boolean network on the original digraph have a fixed point? (A subdivision replaces arcs by finite directed paths with mutually disjoint new internal vertices.)
\item The general problem posed by Rabern et al. in 2013 concerns a complete characterization of dangerous digraphs. What graph-theoretic conditions characterize dangerous digraphs, or digraphs of infinite character?
\end{enumerate}


\begin{thebibliography}{99}

\bibitem{Wen} L. Wen, Semantic paradoxes as equations, \emph{The Mathematical Intelligencer} \textbf{23} (2001), 43--48. \href{https://doi.org/10.1007/BF03024517}{doi:10.1007/BF03024517}.

\bibitem{Hsiung2017} M. Hsiung, Boolean paradoxes and revision periods, \emph{Studia Logica} \textbf{105} (2017), 881--914.

\bibitem{Yablo} S. Yablo, Paradox without self-reference, \emph{Analysis} \textbf{53} (1993), 251--252.

\bibitem{RRM} L. Rabern, B. Rabern and M. Macauley, Dangerous reference graphs and semantic paradoxes, \emph{Journal of Philosophical Logic} \textbf{42} (2013), 727--765. \url{https://www.research.ed.ac.uk/files/15024052/danger_final.pdf}

\bibitem{BS} T. Beringer and T. Schindler, A graph-theoretic analysis of the semantic paradoxes, \emph{Bulletin of Symbolic Logic} \textbf{23} (2017), 442--492. \href{https://doi.org/10.1017/bsl.2017.37}{doi:10.1017/bsl.2017.37}.

\bibitem{Hsiung} M. Hsiung, Reference digraphs of non-self-referential paradoxes, \emph{Review of Symbolic Logic} \textbf{18} (2025). \href{https://doi.org/10.1017/S1755020324000200}{doi:10.1017/S1755020324000200}.

\bibitem{Beringer} T. Beringer, \emph{Reference Patterns of Semantic Paradoxes and the Problem of Their Graph-Theoretic Characterization}, doctoral dissertation, Ludwig-Maximilians-Universit\"at M\"unchen, 2025. \url{https://edoc.ub.uni-muenchen.de/35655/}

\bibitem{DW} S. Dyrkolbotn, Claude Fable 5.2, and M. Walicki, Parity-safe digraphs with countably many ends are kernel-perfect, preprint, 2026. \href{https://arxiv.org/abs/2611.29786}{arXiv:2611.29786}.

\end{thebibliography}
\end{document}